\documentclass[11pt,a4paper]{amsart}
\usepackage[foot]{amsaddr}
\usepackage{hyperref}
\usepackage{amsmath,amsfonts,amsthm,amssymb,mathtools} 
\usepackage[margin=2cm,bottom=2cm,top=2cm,footskip=1cm]{geometry}
\newcommand\R{{\mathbb R}}
\newcommand\Z{{\mathbb Z}} \newtheorem{thm}{Theorem}
\newtheorem{lemma}{Lemma}
\newtheorem{cor}{Corollary} \newtheorem{prop}{Proposition}
\theoremstyle{remark}
\newtheorem*{rmq}{Remark}
\newcommand{\dd}{\,\mathrm d}
\DeclareMathOperator{\dist}{dist}
\DeclareMathOperator{\diam}{diam}

\begin{document}

\title{A short proof of the endpoint bilinear restriction estimate for the paraboloid}

\author{Oana Ivanovici${}^{1}$}
\address{${}^{1}$Sorbonne Universit\'e, CNRS, LJLL, F-75005 Paris, France}
\email{oana.ivanovici@math.cnrs.fr}

\author{Fabrice Planchon$^{2,3}$}
\address{$^{2}$Sorbonne Universit\'e, CNRS, IMJ-PRG, F-75005 Paris, France}
\address{$^{3}$Institut universitaire de France (IUF), France}
\email{fabrice.planchon@sorbonne-universite.fr}

\thanks{{\it Key words} Bilinear restriction, paraboloid, cone, Schr\"odinger equation.}
\begin{abstract}
We give a short proof of the Klainerman--Machedon conjecture, that is, the bilinear restriction estimate for the cone and the paraboloid in $\R^{1+d}$, $d\ge2$, for all $q\geq(d+3)/(d+1)$. We also prove the endpoint estimate, which was open in general, for any two transverse hypersurfaces whose second fundamental forms are non-degenerate on the intersection of the tangent spaces: this includes paraboloids of arbitrary signature. We do so without using induction on scales or decomposing the waves into~wave~packets.
\end{abstract}

\maketitle
\abovedisplayskip=3pt plus 2pt minus 1pt
\belowdisplayskip=3pt plus 2pt minus 1pt

\section{Introduction}
\setcounter{footnote}{3}
We are interested in products of two waves on $\R^{1+d}$, $d\geq2$, when the space-time Fourier transform of each wave is
supported on a compact hypersurface. If the two hypersurfaces
are transverse we easily have a bound on such a product
in $L^q(\R^{1+d})$ by the $L^2$ norms of the data for $q=2$, but as soon as $q<2$ we also need the hypersurfaces to be curved, and one cannot go below
$q=(d+3)/(d+1)$, by a variant of the classical Knapp counterexample. For the cone and the paraboloid, Klainerman and Machedon conjectured in 1997\footnote{The second author, then a postdoc, was at the MSRI workshop in July 1997 and believes he heard Klainerman state the conjecture there.} that the estimate holds for all $q\geq(d+3)/(d+1)$, see~\cite{TVV,Bej}. Here we give a short proof of the endpoint estimate for general hypersurfaces, with curvatures of any sign, which was left open in~\cite{Bej}, and therefore of their conjecture.

\begin{thm}\label{thm}
Let $d\ge2$, let $K_1,K_2$ be compact subsets of $\R^d$ and let $\phi_i$ be smooth and real-valued near $K_i$. For every $\xi_i\in K_i$, $i=1,2$, assume that
\begin{equation*}\tag{G}\label{border}
 a=\nabla\phi_1(\xi_1)-\nabla\phi_2(\xi_2)\ne0,\qquad
 D^2\phi_i(\xi_i)|_{a^\perp}\ \text{is non-degenerate},\quad i=1,2.
\end{equation*}
For $f,g\in L^2(\R^d)$ with Fourier transforms supported in $K_1,K_2$ respectively, we have
\begin{equation}\label{endpoint}
 \bigl\|(e^{-it\phi_1(-i\nabla)}f)(e^{-it\phi_2(-i\nabla)}g)\bigr\|_{L^q(\R^{1+d})}
 \le C_{K_1,K_2,\phi_1,\phi_2}\|f\|_2\|g\|_2,\qquad q=\frac{d+3}{d+1}\,.
\end{equation}
\end{thm}
Let us explain the geometry behind~\eqref{border} in relation to the two graphs $\{(-\phi_i(\xi),\xi)\}$, $i=1,2$: the condition on $a$ tells us that they are transverse; the second condition is a non-degeneracy condition on the second fundamental forms. Indeed, the tangent vectors are $(-\nabla\phi_i(\xi_i)\cdot h,h)$, $h\in\R^d$; such a vector is tangent to both graphs if and only if $h\perp a$, and on the intersection of the tangent spaces the second fundamental forms are, up to scalar factors, the restrictions to $a^\perp$ of $B_i=D^2\phi_i(\xi_i)$.
  The second condition tells us that both kernels are trivial, and by stationary phase in the directions of $a^\perp$ each of the two waves disperses.
\begin{cor}\label{cases}
Let $\phi_1(\xi)=\phi_2(\xi)=\xi^{\top}H\xi/2$, where $H$ is symmetric and invertible. Estimate~\eqref{endpoint} holds if $(\xi_1-\xi_2)^{\top}H(\xi_1-\xi_2)\neq0$ for all $\xi_1\in K_1$, $\xi_2\in K_2$.
\end{cor}
To see this, we first notice that $a=H(\xi_1-\xi_2)$ does not vanish. If $h\perp a$ is in the kernel of the restriction of $H$ to $a^\perp$, then $Hh=\lambda a$ for some $\lambda\in\R$, hence $h=\lambda(\xi_1-\xi_2)$, and $0=a\cdot h=\lambda(\xi_1-\xi_2)^{\top}H(\xi_1-\xi_2)$ gives $\lambda=0$ and $h=0$. For $H=I$, the condition just means that $K_1$ and $K_2$ are disjoint. We may also apply Theorem~\ref{thm} to the cone, $\phi_i(\xi)=|\xi|$, if $0\notin K_1\cup K_2$ and if $\xi_1/|\xi_1|\neq\xi_2/|\xi_2|$ for all $\xi_i\in K_i$. Indeed, $B_i$ is nonnegative and its only null direction is $\xi_i$, and if $\xi_i$ were orthogonal to $a$ the two directions $\xi_1/|\xi_1|$ and $\xi_2/|\xi_2|$ would be the same.

For the cone, Wolff~\cite{Wolff} proved the estimate away from the endpoint, and Tao~\cite{TaoCone} then obtained the endpoint. For the paraboloid, Tao~\cite{Tao} proved the estimate for $q>(d+3)/(d+1)$; the endpoint itself is stated by J.~Lee~\cite{JLee} and, in a mixed-norm setting, by J.~U.~Yang~\cite{Yang}. For quadratic surfaces with curvatures of different signs, the estimate away from the endpoint was proved by S.~Lee~\cite{SLee} and, for the hyperbolic paraboloid in $\R^3$, by Vargas~\cite{Vargas}. For general hypersurfaces, Bejenaru~\cite{Bej} proved the estimate in the range $(d+3)/(d+1)<q\leq2$ under transversality and curvature assumptions: the conjecture of Klainerman and Machedon was expected to hold for such hypersurfaces as well, but the endpoint remained open, see~\cite{Bej}. Earlier, S.~Lee and Vargas~\cite{LV} had considered conic surfaces with one or more vanishing curvatures, and as explained in~\cite{Bej}, their arguments also apply to general hypersurfaces, away from the endpoint. For Hamiltonian flows with rough coefficients, Schippa and Tataru~\cite{ST} recently proved a local estimate at $q=(d+3)/(d+1)$ with a loss of $R^\varepsilon$ on cubes of size $R$, using wave packets and induction on scales. Theorem~\ref{thm} gives the endpoint under the assumptions of~\cite{Bej}; in particular, at most one curvature of each hypersurface may vanish.

We came to this question through spectral projectors: in~\cite{IP} we needed a bilinear estimate for vector-valued waves with $q=(3d+8)/(3d+2)$, and we proved it for $q>(d+3)/(d+1)$, using almost orthogonality on pairs of time intervals. The summation argument given here is different and reaches the endpoint, including for the vector-valued waves of~\cite{IP}, under the same assumptions (see the final remark).

When this work was completed, we learned that Temur~\cite{Tem} had independently proved $k$-linear endpoint estimates for $2\leq k\leq d$. The proof in~\cite{Tem} relies on wave packets, polynomial partitioning, multilinear Kakeya estimates and an induction on the radius of balls. For $k=2$ the assumptions are those of Theorem~\ref{thm}, but if $d-1$ is even the restriction of $D^2\phi_i(\xi_i)$ to $a^\perp$ is also required to have different numbers of positive and negative eigenvalues. We do not need this condition.

\section{The endpoint estimate}
\subsection{Duality}
We follow the duality argument of~\cite{IP}. After a finite partition, we may assume
that $K_i\subset B(v_i,\epsilon)$ for $i=1,2$, where $v_i\in K_i$ and
$\epsilon$ is small enough in terms of~\eqref{border} and the phases: by
compactness, we may choose it uniformly in $v_1,v_2$. Let $a_i$ be a
smooth cutoff, equal to one on $B(v_i,\epsilon)$ and supported in
$B(v_i,2\epsilon)$. With $z=(t,x)\in\R^{1+d}$, we set
$$
 p_i(\xi)=(-\phi_i(\xi),\xi),\qquad
 U_i f(z)=\frac1{(2\pi)^d}\int e^{iz\cdot p_i(\xi)}a_i(\xi)\widehat f(\xi)\dd\xi,
 \qquad \widehat f(\xi)=\int e^{-ix\cdot\xi}f(x)\dd x ,
$$
so that $U_1f$ and $U_2g$ are our two waves. All test
functions $F,G$ below will be bounded, measurable and compactly supported in
$\R^{1+d}$ as we will often restrict them to subsets in time,
and this class is preserved. To such an $F$ we associate the operator $A_F$ on $L^2(\R^d)$ for
which
$$
 \langle A_F g,f\rangle=\int F\,U_2g\,\overline{U_1 f}\dd z,
 \qquad A_Fg=U_1^*(F U_2g),
$$
where, for $H\in L^1_tL^2_x$, $U_i^*H$ is defined by duality and
$\|U_i^*H\|_2\le\|a_i\|_\infty\|H\|_{L^1_tL^2_x}$. Replacing $U_1f$ by its
complex conjugate does not change $|U_1f\,U_2g|$, and by duality the theorem
will follow from
\begin{equation}\label{dual}
 \|A_F\|\lesssim\|F\|_{q'},\qquad q'=(d+3)/2 .
\end{equation}
For any measurable $E\subset\R$, let $F_E=F\mathbf 1_{t\in E}$. At each time,
$U_i$ is bounded from $L^2$ to $L^2$ and, as the frequencies are bounded, from
$L^2$ to $L^\infty$, uniformly in time. Using Plancherel and Cauchy--Schwarz we
get, for any bounded interval $I$,
\begin{equation}\label{trivial}
 \|A_{F_I}\|\lesssim |I|^{1-1/s}\|F_I\|_s,\qquad 1\leq s\leq\infty .
\end{equation}
For two separated intervals we have a second estimate:
\begin{prop}\label{cross}
Let $M\geq1$ and let $I,K$ be disjoint intervals with $0<L=\diam(I\cup K)\leq M\dist(I,K)$. Then for all test functions $F,G$,
\begin{equation}\label{cross2}
 \|A_{F_I}^*A_{G_K}^{\vphantom{*}}\|+\|A_{F_I}^{\vphantom{*}}A_{G_K}^*\|
 \leq C_M L^{(1-d)/2}\|F_I\|_2\|G_K\|_2 .
\end{equation}
\end{prop}

We postpone the proof to Section~\ref{sec:cross}. Here and in the sequel, constants may depend on $d$, the phases and the cutoffs $a_i$.

We would like to replace $L^2$ norms by $L^{q'}$ norms in~\eqref{cross2}, and
for this we interpolate with~\eqref{trivial}: for fixed $I,K$ and fixed unit
vectors $g,g'$, the form $(F,G)\mapsto\langle A_{G_K}g',A_{F_I}g\rangle$ is
bounded on $L^\infty\times L^\infty$ by $C|I||K|$ and on $L^2\times L^2$ by
$C_ML^{(1-d)/2}$. We use complex interpolation with parameter $2/q'$, and,
noticing that $(1-d)/q'=-2(1-2/q')$, we therefore obtain (the adjoints being
similar)
\begin{equation}\label{gain}
 \|A_{F_I}^*A_{G_K}^{\vphantom{*}}\|+\|A_{F_I}^{\vphantom{*}}A_{G_K}^*\|
 \leq C_M\left(\frac{|I||K|}{L^2}\right)^\alpha\|F_I\|_{q'}\|G_K\|_{q'},
 \qquad \alpha=1-\frac2{q'}=\frac{d-1}{d+3}.
\end{equation}
Should we interpolate
to get $L^s$ norms instead, for some other $s\geq2$, we would get $(|I||K|)^{1-2/s}L^{(1-d)/s}$, which is
homogeneous of degree $2-(d+3)/s$ with respect to the lengths: $q'$ is the
only exponent for which this degree is zero, and then
$(|I||K|/L^2)^\alpha$ remains the same if $I$ and $K$ are dilated together.
Of course there is nothing to gain from this factor when $|I|$ and $|K|$
are both comparable to $L$. This is why, in the next subsection, $I$ will be
fixed and we will sum over the distances to $I$, using the factor
$(|I|/L)^\alpha$.

\subsection{Summation over the time intervals}
For $R>0$ let $\mathsf B_R$ be the best constant in~\eqref{dual}
for test functions supported in $|t|\leq R$.
By~\eqref{trivial}, $\mathsf B_R\lesssim (2R)^{1/q}$ is finite, and
we seek a bound independent of $R$.
We will estimate an even power of $\|A_F\|$ so as to apply
\eqref{gain} to two consecutive factors. We take
$N=2\lceil q'\rceil$ and, for such a test function $F$ with
$\|F\|_{q'}=1$ and $E\subset\R$, we set
$$
 P(E)=(A_{F_E}^*A_{F_E}^{\vphantom{*}})^{N/2}.
$$
Then $\|P(\R)\|=\|A_F\|^N$ and, by definition of $\mathsf B_R$,
$$
 \|P(E)\|=\|A_{F_E}\|^N\leq\mathsf B_R^N\left(\int_E\|F(t,\cdot)\|_{q'}^{q'}\dd t\right)^{N/q'}.
$$
For $0<\theta<1/2$ to be chosen later, we take a closed interval
$I_0$ of minimal length $\ell$ such that
$\|F_{I_0}\|_{q'}^{q'}=\theta$. For the cone,
Tao~\cite{TaoCone} uses a similar criterion to select a radius
of energy concentration.
Let $I_j=(1+j/(N-1))I_0$, $0\leq j\leq N-1$, with the same
centre as $I_0$. Each half of $I_{N-1}=2I_0$ has length $\ell$,
so by minimality the integral of $\|F(t,\cdot)\|_{q'}^{q'}$
over either half is at most $\theta$. Hence
$$
\|F_{2I_0}\|_{q'}^{q'}\leq2\theta\quad\text{ and }\quad
\|F_{I_0^c}\|_{q'}^{q'}=1-\theta\,.
$$
We have cut $\R$ into $N+1$ pieces, namely $I_0$, the annuli
$I_j\setminus I_{j-1}$ with $1\leq j\leq N-1$, and $(2I_0)^c$. If we expand
$P(\R)$ over these pieces we get $(N+1)^N$ products, and we call $V$ the sum
of those in which both $I_0$ and $(2I_0)^c$ appear. Products without $I_0$ add up to $P(I_0^c)$, products without $(2I_0)^c$ add up to $P(2I_0)$, and we just have to remove
$P(2I_0\setminus I_0)$, which was counted twice:
$$
 P(\R)=P(I_0^c)+P(2I_0)-P(2I_0\setminus I_0)+V\,.
$$
Now, $P(2I_0\setminus I_0)$ is a positive operator and comes with the good
sign: computing the quadratic form on unit vectors, we may just ignore it,
and
$$
 \|A_F\|^N\leq 2\max(1-\theta,2\theta)^{N/q'}\mathsf B_R^N+\|V\|\,.
$$
We are left with $V$, for which we claim that
$\|V\|\lesssim_N\mathsf B_R^{N-2}$. In each product in $V$, at most $N-2$ factors come from the
$N-1$ annuli. By the pigeonhole principle, one of the annuli,
say $I_j\setminus I_{j-1}$, does not occur. Thus each factor
comes either from $I=I_{j-1}$ or from $I_j^c$, and since both
cases occur, two consecutive factors must be of different kinds.

Let $E\subset I$ and $E'\subset I_j^c$ be the sets of the partition from
which these two factors come. We leave $F_E$ as it is and decompose
$F_{E'}$ according to the distance to $I$. If $I=[t_-,t_+]$ and
$\delta=\dist(I,I_j^c)=\ell/(2(N-1))$, let $ K_k^+=[t_++2^k\delta,t_++2^{k+1}\delta]$ and
$ K_k^-=[t_--2^{k+1}\delta,t_--2^k\delta]$, for $k\in \mathbb{N}$.
These intervals cover $I_j^c$ and overlap only at their endpoints, hence
$F_{E'}=\sum_K F_{E'\cap K}$ almost everywhere, and the sum is finite as $F$
has compact support. If $K$ is one of the $K_k^\pm$, then
$$
 |K|=2^k\delta=\dist(I,K)\leq L=|I|+2^k\delta+2^k\delta\leq (4(N-1)+2)\dist(I,K)\,,
$$
where we used that $|I|\leq2\ell=4(N-1)\delta$. We are therefore in a
position to apply~\eqref{gain} to $F_E$ and $F_{E'}$ on the intervals $I$
and $K$, with $M=4(N-1)+2$. Here $|I||K|/L^2\leq4(N-1)2^{-k}$, and we sum
the powers $\alpha$ of these bounds over $k$ to get
$$
 \|A_{F_E}^*A_{F_{E'}}^{\vphantom{*}}\|+\|A_{F_E}^{\vphantom{*}}A_{F_{E'}}^*\|
 \leq 2C_M\sum_{k\geq0}\bigl(4(N-1)2^{-k}\bigr)^\alpha\leq C_N\,.
$$
Notice that $\ell$ has disappeared from this bound: $C_N$ does not depend
on $\ell$, nor on $R$ or $F$. Up to taking adjoints, we have
estimated our two consecutive factors, whatever their order, and for the
$N-2$ other ones we use that their norm is at most $\mathsf B_R$. There are
at most $(N+1)^N$ products in $V$, and the claim follows, with
$\|V\|\leq (N+1)^NC_N\mathsf B_R^{N-2}$.

It remains to choose $\theta$. We take $\theta=1/3$, so that $1-\theta=2\theta=2/3$, and since $N/q'\geq2$ we have
$2(2/3)^{N/q'}\leq8/9$. Taking the supremum over all $F$, we obtain
$\mathsf B_R^N/9\leq C'_N\mathsf B_R^{N-2}$, and a bound on
$\mathsf B_R$ which is uniform in $R$. This proves~\eqref{dual} and
Theorem~\ref{thm}, provided that Proposition~\ref{cross} holds.

\section{Almost orthogonality for time-separated intervals}\label{sec:cross}

\subsection{Local energy}
The following is a weighted version of the local energy estimate
of~\cite[Lemma~6]{IP}. Let us denote by $\Gamma_i$ the convolution kernel of
$U_iU_i^*$,
$$
 \Gamma_i(t,x)=(2\pi)^{-d}\int e^{i(x\cdot\xi-t\phi_i(\xi))}|a_i(\xi)|^2\dd\xi .
$$
The gradient of its phase with respect to $\xi$ is $x-t\nabla\phi_i(\xi)$. Therefore, if
$|x-tv|\geq\sigma |z|$ for all $v\in V_i=\nabla\phi_i(B(v_i,2\epsilon))$, we may integrate by
parts as many times as we wish and get, for every $m$,
\begin{equation}\label{rapid}
 |\Gamma_i(z)|\leq C_{m,\sigma}(1+|z|)^{-m}\,.
\end{equation}

Let $r\geq1$. We cut $\R^{1+d}$ into cubes of side $r$, namely
$\mathsf q_c=c+[-r/2,r/2)^{1+d}$ for $c=(t_c,x_c)\in r\Z^{1+d}$. We would
like to localise a wave to such a cube and still know where its Fourier
transform is supported, hence we use
$\chi_c(z)=\chi((z-c)/r)$, where $\chi$ is a Schwartz function with Fourier
support in the unit ball and $|\chi|\geq1$ on $[-1/2,1/2]^{1+d}$.
\begin{lemma}\label{energy}
Let $\mathcal C\subset r\Z^{1+d}$ and $\sigma>0$. Assume that for $c,c'\in\mathcal C$ with $|c-c'|\ge r/\sigma$,
\begin{equation}\label{trans}
 |x_c-x_{c'}-(t_c-t_{c'})v|\ge\sigma|c-c'|,\qquad v\in V_2.
\end{equation}
Then $\sum_{c\in\mathcal C}\|\chi_c U_2g\|_2^2\le C_\sigma r\|g\|_2^2$.
\end{lemma}
\begin{proof}
The terms are nonnegative and~\eqref{trans} is inherited by subsets, so it is enough to consider finite sets $\mathcal C$,
as long as the constant does not depend on the number of cubes. We begin
with $\mathbf 1_{\mathsf q_c}$ in place of $\chi_c$. The cubes are disjoint
and if $E$ is their union, the left-hand side is now
$\|\mathbf 1_E U_2g\|_2^2$: by the usual $TT^*$ argument, we have to prove
that $\mathbf 1_E U_2U_2^*\mathbf 1_E$ is bounded on $L^2(\R^{1+d})$, with
norm $O_\sigma(r)$. Its kernel is $\Gamma_2(z-z')$, restricted to $E\times E$.
Where $|t-t'|\leq C_\sigma r$, we do not need any decay: for each $t,t'$ the
operator in $x$ is bounded on $L^2(\R^d)$, by Plancherel, and then
Schur's test in time gives $O_\sigma(r)$. Where $|t-t'|>C_\sigma r$, let $c,c'$ be the centres of
the cubes containing $z,z'$. If $C_\sigma$ is large then
$|c-c'|\geq r/\sigma$ and~\eqref{trans} holds; moreover $z-c$ and $z'-c'$ are
$O(r)$, so that, with a larger $C_\sigma$ if necessary,
$$
|x-x'-(t-t')v|\geq(\sigma/2)|z-z'|,\qquad v\in V_2\,.
$$
We may then use~\eqref{rapid} with $m>d+1$: this part of the kernel is
integrable, in $z$ as well as in $z'$, and Schur's test provides a bound
which does not depend on $r$.

It remains to replace $\mathbf 1_{\mathsf q_c}$ by $\chi_c$. For a given
$\nu\in\Z^{1+d}$, consider the cubes $\mathsf q_{c+r\nu}$ with
$c\in\mathcal C$. As~\eqref{trans} involves only the differences $c-c'$, we
may apply what we just proved to these cubes, with a constant which does not
depend on $\nu$. Now, $\chi$ is rapidly decreasing, hence
$|\chi_c|^2\leq C_m(1+|\nu|)^{-m}$ on $\mathsf q_{c+r\nu}$, and we sum over
$\nu$.
\end{proof}

\subsection{Proof of Proposition~\ref{cross}}
Here we follow Lemma 8 in~\cite{IP}, except for a frequency decomposition of
the kernel, as the kernel estimate assumed there fails for the cone.
Let $F_1=F_I$ and $F_2=G_K$, and let $g_1,g_2$ be two unit vectors.
We estimate $\langle A_{F_2}g_2,A_{F_1}g_1\rangle$, and this takes care of
$A_{F_I}^*A_{G_K}^{\vphantom{*}}$. The other operator in~\eqref{cross2} is
dealt with in the same way, once we have exchanged $U_1$ and $U_2$ and
conjugated the test functions.
Applying~\eqref{trivial} twice, with $s=2$,
we already know that our form is at most $CL\|F_1\|_2\|F_2\|_2$. Hence there
is nothing more to prove if $L$ is bounded, and we only need to consider
large values of $L$, where large depends on $M$.

We set $r=\sqrt L$, which is the usual scale for wave packets. However, we
will not need to decompose $g_1$ and $g_2$ into wave packets: we only cut
$\R^{1+d}$ into cubes of side $r$ and the frequencies in the kernel of
$U_1U_1^*$ into pieces of size $1/r$, expand each of these pieces on each
pair of cubes, and use Lemma~\ref{energy} for $U_2g_1$ and $U_2g_2$. Set
$G_j=F_j U_2g_j$, for which $\|G_j\|_2\lesssim\|F_j\|_2$. We are left with
estimating
\begin{equation}\label{integral}
 \iint \Gamma_1(z-z')\overline{G_1(z)}G_2(z')\dd z\dd z'.
\end{equation}

\subsubsection{Expanding the kernel on cubes}
Let $\mathsf q_c$ and $\mathsf q_{c'}$ be two cubes which meet the supports
of $F_1$ and $F_2$ respectively. Because $I$ and $K$ are separated, we have
$L/(2M)\leq |t_c-t_{c'}|\leq2L$. For the paraboloid, the phase of
$\Gamma_1$ on these two cubes is stationary only for frequencies close to
$(x_c-x_{c'})/(t_c-t_{c'})$, while for the cone, this ratio only provides the direction
of these frequencies. We therefore cut the kernel into pieces of frequency width $1/r$,
but we will not estimate these pieces separately: we sum over them and over the cubes at the same time.
Let $\psi$ be a smooth function with compact support such that
$\sum_{\rho\in r^{-1}\Z^d}\psi(r(\xi-\rho))=1$. Let $z=c+ru$,
$z'=c'+ru'$, and change variables in the integral defining $\Gamma_1$, with
$\xi=\rho+\eta/r$ in the piece at $\rho$. We get
$$
 \Gamma_1(z-z')=r^{-d}\sum_\rho e^{i(z-z')\cdot p_1(\rho)}W_\rho(u,u'),\qquad
 W_\rho=(2\pi)^{-d}\int e^{i\Phi_\rho}\psi(\eta)|a_1(\rho+\eta/r)|^2\dd\eta ,
$$
where we only sum over those $\rho$ at distance $O(1/r)$ from the support of $a_1$, as the
other terms vanish. With $v_\rho=\nabla\phi_1(\rho)$ and $u-u'=(\tau,y)\in\R\times\R^d$, the phase is
$$
 \Phi_\rho=\frac1r\bigl(x_c-x_{c'}-(t_c-t_{c'})v_\rho\bigr)\cdot\eta+
 (y-\tau v_\rho)\cdot\eta
 -(t-t')\big(\phi_1(\rho+\eta/r)-\phi_1(\rho)-v_\rho\cdot\eta/r\big).
$$
Let $\kappa=\kappa(c,c',\rho)\in\Z^d$ be such that
\begin{equation}\label{shift}
 x_c-x_{c'}-(t_c-t_{c'})v_\rho\in r\kappa+[-r/2,r/2)^d \,,
\end{equation}
then, as $|t-t'|\lesssim r^2$ and $\eta$ is bounded, by Taylor's formula $\Phi_\rho-\kappa\cdot\eta$
and all its derivatives in $u,u'$ and $\eta$ are bounded on
$|u|_\infty,|u'|_\infty\leq1$. Integrating by parts, we get that $W_\rho$ and each of
its derivatives in $u,u'$ are $O_m((1+|\kappa|)^{-m})$ for every $m$.

Next, we would like to separate the variables $u$ and $u'$ in $W_\rho$. We
multiply $W_\rho$ by two smooth cutoffs, one in $u$ and one in $u'$, both of them
supported in $(-1,1)^{1+d}$ and equal to one on the unit cube centred at
zero, and we expand the product in a Fourier series of period two. Its
coefficient $b_{\mu_1\mu_2}(c,c',\rho)$ of index $(\mu_1,-\mu_2)$ is
$O_m((1+|\mu_1|+|\mu_2|+|\kappa|)^{-m})$ for all $m$. If we
define
$$
 \mathcal I_j(c,\rho,\mu_j)=\int_{\mathsf q_c}e^{-iz\cdot p_1(\rho)-i\pi\mu_j\cdot(z-c)/r}G_j(z)\dd z,
$$
then the piece at $\rho$, for the pair $(c,c')$, contributes to~\eqref{integral} with
$$
 r^{-d}\sum_{\mu_1,\mu_2\in\Z^{1+d}} b_{\mu_1\mu_2}(c,c',\rho)\,
 \overline{\mathcal I_1(c,\rho,\mu_1)}\,\mathcal I_2(c',\rho,\mu_2)\,.
$$

\subsubsection{Summation over the cubes}
Because of the decay of $b_{\mu_1\mu_2}$ we may fix $\mu_1$, $\mu_2$ and $\kappa\in\Z^d$, and
only consider the triples $(c,c',\rho)$ as above which satisfy~\eqref{shift} with this $\kappa$,
as long as our bounds do not depend on $\mu_1,\mu_2$ and $\kappa$. For
functions on $\R^{1+d}$ we use
$\widehat H(\zeta)=\int e^{-iz\cdot\zeta}H(z)\dd z$, and since $\widehat\chi$ is
supported in the unit ball, the Fourier transform of $\chi_cU_2g_j$ is
supported close to a piece of the second graph, namely in
$$
\Omega=\{\zeta:\dist(\zeta,p_2(B(v_2,2\epsilon)))\leq 1/r\}\,.
$$
On $\mathsf q_c$ we have $|\chi_c|\geq1$, hence we may set
$\widetilde F_{j,c}=e^{-i\pi\mu_j\cdot(z-c)/r}F_j/\chi_c$ there, and
$\widetilde F_{j,c}=0$ elsewhere. With this notation $\mathcal I_j(c,\rho,\mu_j)$
is nothing but the Fourier transform of $\widetilde F_{j,c}\,\chi_c U_2 g_j$
at the point $p_1(\rho)$, which is a convolution, and by Cauchy--Schwarz and
Plancherel
$$
 |\mathcal I_j(c,\rho,\mu_j)|\lesssim \mathsf f_{j,c}(\rho)\,\mathsf n_{j,c},\qquad
 \mathsf f_{j,c}(\rho)^2=\int_\Omega\Bigl|\widehat{\widetilde F}_{j,c}(p_1(\rho)-\zeta)\Bigr|^2\dd\zeta,\qquad
 \mathsf n_{j,c}=\|\chi_c U_2g_j\|_2 .
$$
Let us fix $c$ and look at $\mathsf f_{1,c}(\rho)$: it depends on $\rho$ only
through the set $p_1(\rho)-\Omega$. This is what allows us to sum
$\mathsf n_{2,c'}^2$ over $c'$ and $\rho$, and we will prove the following
analogue of $(47)$ in~\cite{IP},
\begin{equation}\label{main}
 \sum_{c,c',\rho}\mathsf f_{1,c}(\rho)^2\,\mathsf n_{2,c'}^2\lesssim_M r\|F_1\|_2^2 .
\end{equation}
If we change variables and set $\zeta'=p_1(\rho)-\zeta$, the left-hand side becomes
$$
 \sum_c\int\Bigl|\widehat{\widetilde F}_{1,c}(\zeta')\Bigr|^2
 \sum_{(c',\rho)\in\mathcal C(c,\zeta')}\mathsf n_{2,c'}^2\dd\zeta',
\qquad \mathcal C(c,\zeta')=\{(c',\rho):p_1(\rho)-\zeta'\in\Omega\},
$$
with the same restriction on $(c,c',\rho)$. Suppose that the centres $c'$ which
appear in $\mathcal C(c,\zeta')$ satisfy the assumption of Lemma~\ref{energy} with $1/\sigma\lesssim_M1$,
and that each of them appears with $O_M(1)$ values of $\rho$: then
the lemma tells us that the sum over $(c',\rho)$ is $O_M(r)$,
and~\eqref{main} follows from Plancherel, as
$\sum_c\|\widetilde F_{1,c}\|_2^2\leq\|F_1\|_2^2$.

\subsubsection{Transversality}
We are left with proving these two properties of $\mathcal C(c,\zeta')$. Let
$(c'_1,\rho_1)$ and $(c'_2,\rho_2)$ be two of its elements, and $h=\rho_1-\rho_2$. By definition of
$\Omega$, there exist $\omega_k\in B(v_2,2\epsilon)$ such that
$p_1(\rho_k)-\zeta'=p_2(\omega_k)+O(1/r)$, $k=1,2$. Subtracting, $\zeta'$ disappears: the last $d$ components give $\omega_1-\omega_2=h+O(1/r)$, and the
first one gives
$\phi_1(\rho_1)-\phi_1(\rho_2)-\bigl(\phi_2(\omega_1)-\phi_2(\omega_2)\bigr)=O(1/r)$.
As $\rho_k-v_1$ and
$\omega_k-v_2$ are $O(\epsilon)$, by the mean value theorem this last relation becomes
$a\cdot h+O(\epsilon|h|)=O(1/r)$, where $a=\nabla\phi_1(v_1)-\nabla\phi_2(v_2)$ as in~\eqref{border}, while
$v_{\rho_1}-v_{\rho_2}=B_1h+O(\epsilon|h|)$ with $B_1=D^2\phi_1(v_1)$. We now relate these velocities to the positions of the cubes: if
$(\Delta t,\Delta x)=c'_1-c'_2$ and $s_k=t_{c'_k}-t_c$, then by~\eqref{shift} we have
$x_{c'_k}-x_c=s_kv_{\rho_k}-r\kappa+O(r)$. As $\kappa$ is the same for $k=1,2$, we get
$\Delta x=s_1v_{\rho_1}-s_2v_{\rho_2}+O(r)$. Since
$\Delta t=s_1-s_2$ and $v_{\rho_2}-v=a+O(\epsilon)$ for any $v\in V_2$, we get with
$b=\Delta t/s_1$
$$
 (\Delta x-v\,\Delta t)/s_1=v_{\rho_1}-v_{\rho_2}+b(v_{\rho_2}-v)+O(r/s_1)
 =B_1h+ba+O(\epsilon(|h|+|b|))+O_M(1/r).
$$
We also have the estimate on $a\cdot h$, and the linear map
$(h,b)\mapsto(B_1h+ba,a\cdot h)$ is invertible by~\eqref{border}: if $a\cdot h=0$ and
$B_1h+ba=0$, then $h$ is in the kernel of the restriction of $B_1$ to $a^\perp$, hence
$h=0$ and $b=0$. If $\epsilon$ is small, independently of $M$,
we may absorb the terms in $\epsilon$, and
$$
 |h|+|b|\lesssim_M |\Delta x-v\,\Delta t|/|s_1|+1/r .
$$
If $c'_1=c'_2$, this is just $|h|\lesssim_M 1/r$, and as $\rho_1,\rho_2$ belong
to $r^{-1}\Z^d$ there are $O_M(1)$ values of $\rho$ for a given $c'$.
In general, we multiply the bound on $b$ by $|s_1|\leq2r^2$ and, as $v$ is
bounded, we get
$$
|c'_1-c'_2|\leq C_M\bigl(|\Delta x-v\,\Delta t|+r\bigr)\,,
$$
where $C_M\geq1$ is uniform in $c$, $\zeta'$, $\kappa$ and $v$. If $|c'_1-c'_2|\geq2C_Mr$ we may absorb the last term, and this
gives~\eqref{trans} with $\sigma=1/(2C_M)$. This proves~\eqref{main}.

We may now exchange $c$ and $c'$, as well as the indices of $F_j$ and $g_j$.
Up to $O(r)$, only the sign of $\kappa$ changes in~\eqref{shift}, and the same proof provides
$\sum_{c,c',\rho}\mathsf f_{2,c'}(\rho)^2\,\mathsf n_{1,c}^2\lesssim_M r\|F_2\|_2^2$,
and by Cauchy--Schwarz the sum of
$|\mathcal I_1(c,\rho,\mu_1)\mathcal I_2(c',\rho,\mu_2)|$ over the triples is
$O_M(r\|F_1\|_2\|F_2\|_2)$.
We finally sum over $\mu_1$, $\mu_2$ and $\kappa$, using the decay of $b_{\mu_1\mu_2}$. With
the factor $r^{-d}$,~\eqref{integral} is therefore bounded
by $C_Mr^{1-d}\|F_1\|_2\|F_2\|_2$.
Since $r=\sqrt L$ this is~\eqref{cross2}, which concludes the proof of Proposition \ref{cross}.\qed

\begin{rmq}
The same proof gives Proposition~1 in~\cite{IP} at the endpoint $q=(d+3)/(d+1)$, for vector-valued waves and under the assumptions of that proposition. We use the Hilbert--Schmidt norm on the test matrices, and we only have to check~\eqref{trivial} and~\eqref{cross2}. Estimate~\eqref{trivial} follows as before from the $L^2$ and $L^\infty$ bounds at fixed time. If the waves vanish for $|t|>R_0$, we intersect $I,K$ with $[-R_0,R_0]$, as in the proof of Proposition~1 in~\cite{IP}; if both intersections are nonempty, their union has diameter between $L/M$ and $L$. Thus Lemma~8 in~\cite{IP} gives~\eqref{cross2} for large $L$, and~\eqref{trivial} with $s=2$ suffices for bounded $L$. This applies in particular to the waves of Section~6.4 in~\cite{IP}, where each component has its own phase $Q_k$. In the non-endpoint range, Candy~\cite{Candy} treats vector-valued waves with a single phase for all components of each family.
\end{rmq}
\medskip
\noindent\textbf{AI use declaration.}
The authors used OpenAI's ChatGPT for proof checking and manuscript preparation and independently verified all arguments.

\let\addresses\empty
\end{document}